\documentclass[a4paper,11pt]{amsart}
\usepackage{amsmath}
\usepackage{url,graphicx}
\usepackage{amssymb, color, pstricks-add, manfnt}
\usepackage{amsmath, amsthm,  amsfonts}
\usepackage{mathrsfs}
\usepackage{cite}
\usepackage{multirow}
\usepackage{makecell}
\usepackage{diagbox}
\usepackage{enumerate}
\usepackage[none]{hyphenat}

\theoremstyle{plain}
\newcommand{\diag}{\operatorname{diag}}
\newtheorem{Theorem}{Theorem}[section]
\newtheorem{Lemma}{Lemma}[section]

\theoremstyle{remark}
\newtheorem{remark}{Remark}

\numberwithin{equation}{section}
\numberwithin{figure}{section}
\numberwithin{remark}{section}

\usepackage{autobreak}
\allowdisplaybreaks

\usepackage{hyperref}
\usepackage{cite}

\begin{document}
\begin{sloppypar}

\title{Liouville theorem for the Hessian quotient equations $\sigma_n/\sigma_k=1$}

 \author{Ning Cao}
 \address{School of Mathematics and Shing-Tung Yau Center of Southeast University, Southeast University, Nanjing 211189, P.R. China}
 \email{caoning@seu.edu.cn}	

 \author{Feida Jiang$^*$}
 \address{School of Mathematics and Shing-Tung Yau Center of Southeast University, Southeast University, Nanjing 211189, P.R. China; Shanghai Institute for Mathematics and Interdisciplinary Sciences, Shanghai, 200433, P.R.China}
 \email{jiangfeida@seu.edu.cn}	
	

	\date{\today}
	\thanks{*corresponding author}
	

\begin{abstract}
In this paper, we prove a Liouville theorem for strictly convex entire $C^2$ solutions to the Hessian quotient equations
$$
\frac{\sigma_n}{\sigma_k} (D^2u) = 1 \quad \text{in} \quad \mathbb{R}^n,
$$
where $1\leq k<n$. This result does not require any growth condition on $u$, and therefore resolves an open problem proposed by Bao, Chen, Guan and Ji in Remark 1.3 of [Amer. J. Math. 125 (2003), pp. 301–316], with the case $k=n-1$ already settled in that paper. The key to the proof is establishing the surjectivity of the gradient mapping $Du:\mathbb{R}^n\to\mathbb{R}^n$, thus the Legendre transform of $u$ is defined on all of $\mathbb{R}^n$. Then we apply the Liouville theorem of Shankar and Yuan [Duke Math. J. 171 (2022), pp. 3201–3214] and a very recent rigidity result of Zhou and Zhu [arXiv:2609.20445 (2026)] to the dual $(n-k)$-Hessian equation to yield the desired rigidity result.

\end{abstract}

\maketitle		

\section{Introduction} \label{Section 1}

In this paper, we consider the Liouville theorem for the following class of Hessian quotient equations
\begin{equation} \label{Snk}
    \frac{\sigma_n}{\sigma_k} (D^2u) = 1 \quad \text{in} \quad \mathbb{R}^n,
\end{equation}
where $1\leq k<n$, and $\sigma_k(D^2u)$ denotes the $k$-Hessian operator of $u$ which is defined by
\begin{equation} \label{Sk}
\sigma_k(D^2u):=\sigma_k\left( \lambda(D^2u) \right)=\sum_{1\leq i_1<\cdots<i_k\leq n}\lambda_{i_1}\cdots\lambda_{i_k},
\end{equation}
where $\lambda(D^2u):=(\lambda_1,...,\lambda_n)$ denotes the eigenvalues of the Hessian matrix $D^2u$ and $\sigma_k$ is the $k$-th elementary symmetric polynomial in $n$ variables, and we usually define $\sigma_0 \equiv 1$. The $k$-Hessian operator in \eqref{Sk} is the generalization of the Laplacian and Monge-Amp\`ere operator, which corresponds to the cases of $k=1$ and $k=n$, respectively. For more details of the $k$-Hessian operators, one can refer to \cite{caffarelli1985dirichlet, 1995On, 2009The}.

For the Hessian quotient equations \eqref{Snk}, if $k=0$, the equation becomes the classical Monge-Amp\`ere equation 
\begin{equation} \label{MA}
    \det D^2u=1 \quad \text{in} \quad \mathbb{R}^n.
\end{equation}
A celebrated Liouville theorem due to Jörgens \cite{jorgens1954losungen} $(n=2)$, Calabi \cite{calabi1958improper} $(n\leq 5)$ and Pogorelov \cite{pogorelov1972improper} $(n \geq 2)$ asserts that any classical convex solution of \eqref{MA} must be a quadratic polynomial. Later, a simpler and geometric proof was given by Cheng and Yau \cite{cheng1986complete}; if $1\leq k<n$, Bao, Chen, Guan and Ji \cite{bao2003liouville} proved that any smooth strictly convex solution of \eqref{Snk} must be a quadratic polynomial, under the following upper quadratic growth condition 
\begin{equation} \label{Qg}
    u(x)\leq C(1+|x|^2),\quad \forall x\in\mathbb{R}^n,
\end{equation}
where $C>0$ is a constant. In particular, when $k=n-1$, the authors show this Liouville-type result holds without the assumption \eqref{Qg}. In \cite{du2022necessary}, Du established the necessary and sufficient conditions to Liouville property of the Hessian quotient equations \eqref{Snk} when $k=n-1$ or $k=n-2$, he proved that any smooth strict convex solution $u$ must be a quadratic polynomial if and only if a reverse isoperimetric inequality holds. Moreover, this reverse isoperimetric inequality is equivalent to a volume growth condition and a $L^p$-integrable condition. For Liouville-type results on other types of Hessian quotient equations, we refer the reader to \cite{li2026concavity, lu2026liouville, qiu2026rigidity, mei2026interior}.

In Remark 1.3 of \cite{bao2003liouville}, Bao, Chen, Guan and Ji asked whether, for $1\leq k\leq n-2$, the Liouville-type result for the Hessian quotient equation \eqref{Snk} remains valid for strictly convex solutions without assuming the quadratic growth condition \eqref{Qg}. In this paper, we show that the quadratic growth condition \eqref{Qg} can be removed, and thus answer this question. The main difficulty of the proof is to establish the surjectivity of the gradient mapping $Du:\mathbb{R}^n\to\mathbb{R}^n$ without the quadratic growth assumption; if $u$ satisfies quadratic growth, then surjectivity of $Du$ follows easily, e.g., see \cite{bao2003liouville} or \cite{li2026concavity}. We therefore prove a general gradient surjectivity theorem that holds without any quadratic growth condition and can be applied to the Hessian quotient equation \eqref{Snk} to establish the surjectivity of the gradient of strictly convex solution $u$. This allows us to define the Legendre transform of $u$ on all of $\mathbb{R}^n$, which satisfies a dual $(n-k)$-Hessian equation. We then obtain the Liouville theorem for the Hessian quotient equation \eqref{Snk} without the quadratic growth condition, by using the known Liouville theorems of Shankar and Yuan \cite{shankar-yuan2022} for semiconvex convex entire solutions, (or Chang and Yuan \cite{chang2010liouville} for almost convex entire solutions), and Zhou and Zhu \cite{zhou2026rigidity} for convex entire solutions of Hessian equations.

Henceforth, for a positive definite matrix $A\in\text{Sym}(n)$, we may always assume that its eigenvalues are arranged in increasing order as $\lambda_1(A)\leq\lambda_2(A)\leq\cdots\leq\lambda_n(A)$. We now present our main results as follows.

\begin{Theorem} \label{Th1}
Let \(u\in C^2(\mathbb{R}^n)\) satisfy $D^2u>0$ in $\mathbb{R}^n$, and \(1\le d\le n\). Suppose that for some constants \(0<m\le M<\infty\), such that
\begin{equation} \label{mM}
 m\le \prod_{i=1}^d \lambda_i(D^2u) \le M \quad \text{in} \quad \mathbb{R}^n.
\end{equation}
Then \(Du\) is a global \(C^1\) diffeomorphism onto \(\mathbb{R}^n\).
\end{Theorem}

\begin{remark} \label{remark 1}
To apply the Liouville theorems in \cite{chang2010liouville, shankar-yuan2022, zhou2026rigidity} to the entire convex solution of the Hessian equation, it is necessary to prove Theorem \ref{Th1}. Because for a strict convex function $u\in C^2(\mathbb{R}^n)$ with $D^2u>0$ in $\mathbb{R}^n$, the gradient $Du$ is strictly monotone and thus one-to-one. The Jacobian determinant of the gradient $Du$ is $\det D^2u>0$. Let $\Omega := Du(\mathbb{R}^n)$, thus by the inverse function theorem, $\Omega$ is open and the gradient mapping \(Du:\mathbb{R}^n\to\Omega\) is a $C^1$ diffeomorphism, but $\Omega$ can be a proper subset of \(\mathbb{R}^n\). For example, we consider the following strict convex function
\begin{equation*}
    u(x) = e^{x_1} + \sum_{i=2}^n x_i^2, \quad x\in\mathbb{R}^n.
\end{equation*}
Clearly, we have $D^2u>0$ in $\mathbb{R}^n$, but $\Omega = (0,\infty)\times\mathbb{R}^{n-1}$ is a half-space. Meanwhile, we note that the function $u$ does not satisfy condition \eqref{mM}.
\end{remark}

With the help of Theorem \ref{Th1}, we can obtain the following Liouville theorem for the Hessian quotient equations \eqref{Snk}.

\begin{Theorem} \label{Th2}
Let \(1\le k<n\), and $u\in C^2(\mathbb{R}^n)$ is a strictly convex solution to the Hessian quotient equation \eqref{Snk}, then $u$ must be a quadratic polynomial.
\end{Theorem}

\begin{remark} \label{remark 2}
    To apply Theorem \ref{Th1} to prove Theorem \ref{Th2}, we first note that for any matrix $A>0$ and $d=n-k$, we have
    \[
       \sigma_d(A^{-1}) = \frac{\sigma_k(A)}{\sigma_n(A)}, 
    \]
    and
    \begin{equation*}
        \frac{\sigma_n(A)}{\sigma_k(A)} \le \prod_{i=1}^d \lambda_i(A)  \le \binom nd \frac{\sigma_n(A)}{\sigma_k(A)},
    \end{equation*}
    where $\binom nd = \frac{n!}{d!(n-d)!}$.
\end{remark}

The rest of this paper is organized as follows. In section \ref{Section 2}, we prove two ellipsoid estimates which are key to the proof of Theorem \ref{Th1}. Then in section \ref{Section 3}, we present the complete proof of Theorem \ref{Th1}. Finally, in section \ref{Section 4}, we give the proof of Theorem \ref{Th2} based on Theorem \ref{Th1} and the known Liouville theorem on the Hessian equations.

\vspace{2mm}

\section{Two ellipsoid estimates} \label{Section 2}

In this section, we prove two key ellipsoid estimates which can be applied to the proof of Theorem \ref{Th1}. Let $u\in C^2(\mathbb{R}^n)$ be a strictly convex solution of Hessian quotient equation \eqref{Snk}, without loss of generality, after subtracting the tangent plane of \(u\) at the origin, one may always assume that the normalized condition
\begin{equation} \label{normalized}
    u(0) = 0,\quad Du(0) = 0
\end{equation}
holds throughout this paper, and thus $u\geq0$ by tangent plane inequality. Moreover, for any $h\geq1$, we denote the sub-level set of $u$ by
\begin{equation*}
    S_h := \{x\in\mathbb{R}^n:u(x)<h\}.
\end{equation*}
For any matrix \(A>0\) and $1\leq d\leq n$, we define the operator
\begin{equation*}
    F_d(A):=\sigma_d(A^{-1})^{-1/d}.
\end{equation*}
As in Remark \ref{remark 2}, we can obtain
\begin{equation}
  \left( \frac{\prod_{i=1}^d \lambda_i(A)}{\binom nd} \right)^{1/d} \leq F_d(A) \leq \left( \prod_{i=1}^d \lambda_i(A) \right)^{1/d}.
\end{equation}
In particular, under the condition \eqref{mM}, we have
\begin{equation} \label{F_d bounded}
\left( \frac{m}{\binom nd} \right)^{1/d} \leq F_d(D^2u)\le M^{1/d}, \quad D^2u>0.
\end{equation}
Furthermore, we note that the operator $F_d$ is monotone for positive definite matrix. That is, for any positive definite matrix $0<A\leq B$, we have 
\begin{equation} \label{Fd monotone}
    F_d(A)\leq F_d(B),
\end{equation}
which can be obtained easily by combining $0<B^{-1}\leq A^{-1}$ and Weyl's monotonicity theorem for increasing eigenvalues, see \cite{bhatia1997matrix}.

Next, we establish two ellipsoid estimates which are essential to prove the surjectivity of the gradient mapping in Theorem \ref{Th1}. In what follows, we always assume that $u\in C^2(\mathbb{R}^n)$ satisfying $D^2u>0$ and the normalized condition \eqref{normalized}. Thus, for any $h\geq1$, $S_h$ is a nonempty open convex set. Moreover, we can show that $S_h$ is bounded with
\begin{equation} \label{bounded}
    S_h \subset B_{Ch}(0),\quad \forall h\geq 1,
\end{equation}
for some constant $C>0$ independent of $h$. To see this, since $D^2u>0$, we can obtain $u(x)>0$ for $|x|=1$. Let $c_0:=\min_{|x|=1} u(x)>0$, for any $x\in\mathbb{R}^n$ with $r:=|x|\geq1$, from $x/r = r^{-1}x + (1-r^{-1})0$ and the convexity of $u$, we can obtain 
\begin{equation*}
    u(x)\geq r u(x/r)\geq c_0|x|,\quad \forall|x|\geq 1.
\end{equation*}
Then \eqref{bounded} follows with $C=1+{c_0}^{-1}$. Thus for any $h\geq1$, $\overline S_h$ is a convex body, by John's ellipsoid theorem \cite{john1948extremum}, there exists a John ellipsoid in $\overline S_h$, and we have the following lower ellipsoid estimate.

\begin{Lemma} \label{large}
For any \(h\ge1\), let \(E_h\) be the interior of the John ellipsoid in $\overline S_h$, with center $z_h$ and semiaxes $a_1\geq a_2\geq\cdots\geq a_n>0$. Then, under condition \eqref{mM}, we have
\begin{equation} \label{lower estimate}
    \prod_{i=1}^d a_i \geq c_1 h^{d/2},
\end{equation}
where $c_1>0$ is a constant independent of \(h\).
\end{Lemma}

\begin{proof}
By John's ellipsoid theorem \cite{john1948extremum}, we can obtain the following inclusions
\begin{equation} \label{inclusion}
    E_h\subset S_h\subset z_h+n(E_h-z_h).
\end{equation}
 In principal coordinates about \(z_h\), write
\(A=\diag(a_1,\ldots,a_n)\) and consider the following function
\[
  Q(x) := \frac{c}{2}(|A^{-1}(x-z_h)|^2-n^2), \quad x\in\mathbb{R}^n,
\]
where $c:=2M^{1/d}\,\sigma_d(a_1^2,\ldots,a_n^2)^{1/d}>0$.
Then by \eqref{inclusion}, and $u(x)=h$ for $x\in \partial S_h$, we have
\begin{equation*}
    Q\le0=u-h \quad \text{on} \quad \partial S_h.
\end{equation*}
Moreover, by direct calculation and from \eqref{F_d bounded}, we can obtain
\begin{equation} \label{F_d comparsion}
    F_d(D^2Q) = \left( c^{-d}\sigma_d(a_1^2,\ldots,a_n^2) \right)^{-1/d}  = 2M^{1/d} > F_d(D^2u).
\end{equation}
Since $\overline S_h$ is compact, thus the function $Q-(u-h)$ attains its maximum on $\overline S_h$. If \(Q-(u-h)\) attains a positive interior maximum, then at this maximizer, we have $0<D^2Q\leq D^2u$, and by the monotonicity of $F_d$, we have $F_d(D^2Q)\leq F_d(D^2u)$, which contradicts \eqref{F_d comparsion}. Thus 
\begin{equation*}
    Q \leq u-h \quad \text{on} \quad \overline S_h.
\end{equation*}
Since $0\in S_h$, we have
\begin{equation} \label{Q(0)}
   -\frac{n^2c}{2} \leq Q(0)\le-h.
\end{equation}
Furthermore, we have \(\sigma_d(a_1^2,\ldots,a_n^2) \le \binom nd \big(\prod_{i=1}^d a_i\big)^2\). Combining this with \eqref{Q(0)}, we can derive the desired estimate \eqref{lower estimate} with $c_1 = n^{-d}\binom nd^{-1/2}M^{-1/2}$.
\end{proof}

The second estimate is about an upper ellipsoid estimate in a \(d\)-dimensional affine plane.

\begin{Lemma} \label{small}
Let \(E\) be any \(d\)-dimensional affine plane in $\mathbb{R}^n$, and \(g\in C^2(E)\) be nonnegative with \(D^2_Eg>0\), \(\det D^2_Eg\ge m_0\), and \(g\le h_0\) on an ellipsoid in \(E\) with semiaxes \(b_1, b_2,\ldots,b_d\), then
\begin{equation} \label{upper estimate}
   \prod_{i=1}^d b_i \le c_{2} h_0^{\,d/2}, 
\end{equation}
 where $m_0$ and $h_0$ are positive constants, and $c_2>0$ is a constant depending on $m_0$ and $h_0$.  
\end{Lemma}

\begin{proof}
 In principal coordinates about the center $z$ of the ellipsoid in $E$, write
\(B=\diag(b_1,\ldots,b_d)\) and consider the following function
\begin{equation*}
     Q(x) := \frac{c}{2}(|B^{-1}(x-z)|^2-1) + h_0,\quad x\in \mathbb{R}^d,
\end{equation*}
where $c:=(m_0/2)^{1/d}(\det B)^{2/d}$. On the boundary of the ellipsoid, we have \(Q=h_0\ge g\), and by direct computation, we can obtain
\begin{equation} \label{Qg comparsion}
    \det D^2Q = \frac{c^d}{(\det B)^{2}} = \frac{m_0}{2} <\det D^2_Eg.
\end{equation}
As in Lemma \ref{large}, if $g-Q$ attains a positive interior maximum on the ellipsoid, then at this maximizer, we have $0<D^2_Eg\leq D^2Q$. By Weyl's monotonicity theorem in \cite{bhatia1997matrix}, we can easily obtain $\det D^2_Eg \leq \det D^2Q $, which is a contradiction to \eqref{Qg comparsion}. Thus, we also have $g\leq Q$ in the interior of the ellipsoid. In particular, we have
\begin{equation*}
    0\le g(z)\le Q(z) = h_0-\frac{c}{2},
\end{equation*}
which gives the desired bound \eqref{upper estimate} with $c_2 = 2^{d/2}(2/m_0)^{1/2}$.
\end{proof}

\vspace{2mm}

\section{Surjectivity of the gradient mapping} \label{Section 3}

In this section, we present the proof of Theorem \ref{Th1} by applying the ellipsoid estimates proved in Section \ref{Section 2}. To prove Theorem \ref{Th1}, by Remark \ref{remark 1}, it suffices to prove that the gradient mapping $Du:\mathbb{R}^n\to\mathbb{R}^n$ is surjective, i.e., $\Omega:=Du(\mathbb{R}^n)=\mathbb{R}^n$. 

\begin{proof}[Proof of Theorem \ref{Th1}]
We always assume that the normalized condition \eqref{normalized} holds. For \(d=1\), we have \(D^2u\ge mI\), thus 
$$
u(x)\geq \frac{m}{2}|x|^2, \quad \forall x\in\mathbb{R}^n.
$$ 
Thus for every $p\in\mathbb{R}^n$, \(u(x)-p\cdot x\to+\infty\) as $|x|\to\infty$. By continuity, $u(x)-p\cdot x$ admit a unique minimizer $x_p\in\mathbb{R}^n$, thus $p=Du(x_p)$ and $\Omega=\mathbb{R}^n$. It is worth noting that the case $d=1$ does not require an upper bound assumption in condition \eqref{mM}. 

Next, we assume $d\geq2$. By Remark \ref{remark 1}, we have already known that the gradient image $\Omega$ is open. In fact, $\Omega$ is also convex. To see this, for any \(q\in\operatorname{conv}\Omega\), write \( q=\sum_{i=1}^{s} t_i q_i\), where \(q_i\in\Omega\), \( t_i\ge 0\) and \(\sum_{i=1}^{s} t_i=1\). 
Let \(e_1,\ldots,e_n\) be the standard basis of \(\mathbb{R}^n\). Since \(\Omega\) is open, there exists \(\varepsilon>0\) such that
\[
  P:=\bigl\{q_i\pm\varepsilon e_j: 1\le i\le s,\ 1\le j\le n\bigr\}\subset\Omega.
\]
For each \(p\in P\), choose \(x_p\in\mathbb{R}^n\) with \(Du(x_p)=p\).
The tangent plane inequality for \(u\) gives
\[
  u(x)\ge u(x_p)+p\cdot(x-x_p), \quad \forall x\in\mathbb{R}^n.
\]
Since \(P\) is finite, we may set $ C_q:=\max_{p\in P} \left\{p\cdot x_p-u(x_p)\right\}$. Thus for any $p\in P$, we have
\begin{equation} \label{tangent inequality}
    u(x)\ge p\cdot x-C_q, \quad \forall x\in\mathbb{R}^n.
\end{equation}
Fixing \(j\in\{1,\ldots,n\}\) and applying inequality \eqref{tangent inequality} to \(p=q_i\pm \varepsilon e_j\) and taking the weighted
sum over \(1\leq i\leq s\), we obtain
\begin{equation} \label{Maximize}
    u(x)\ge
  \sum_{i=1}^{s}t_i
  \bigl((q_i\pm\varepsilon e_j)\cdot x-C_q\bigr)
  =q\cdot x\pm\varepsilon x_j-C_q, \quad \forall x\in\mathbb{R}^n.
\end{equation}
Maximizing \eqref{Maximize} over both signs and all coordinates yields
\[
  u(x)-q\cdot x
  \ge \varepsilon\max_{1\le j\le n}|x_j|-C_q
  \ge \frac{\varepsilon}{\sqrt n}\,|x|-C_q, \quad \forall x\in\mathbb{R}^n.
\]
Hence \(u(x)-q\cdot x\to+\infty\) as \(|x|\to\infty\). By continuity, this function attains a global minimum at some \(x_q\in\mathbb{R}^n\).
Consequently, \(q=Du(x_q)\in\Omega\) and \(\Omega = \operatorname{conv}\Omega\), which shows that \(\Omega\) is convex.

Suppose now that \(\Omega\neq\mathbb{R}^n\). Since \(\Omega\) is a nonempty open convex set, thus $\partial\Omega\neq\emptyset$, we may choose a boundary point \(p_*\in\partial\Omega\), then by separating hyperplane theorem (see Lemma 1.3 in \cite{brezis2011functional}), there exists a unit normal \(e\) to a supporting hyperplane at \(p_*\) such that
\begin{equation} \label{supporting hyperplane}
     p\cdot e < p_*\cdot e, \quad \forall p\in\Omega.
\end{equation}
Choose a sequence \(p_j\in\Omega\) for $j\geq1$, such that \(p_j\to p_*\) as $j\to\infty$, and let \(x_j\) satisfy
\(Du(x_j)=p_j\). Set
\[
  \delta_j=(p_*-p_j)\cdot e,\ \ \quad g_j(x)=u(x)-u(x_j)-p_j\cdot(x-x_j).
\]
Then from \eqref{supporting hyperplane}, we have \(\delta_j>0\) and \(\delta_j\to0\) as $j\to\infty$. The convexity of $u$ gives \(g_j\ge0\) on \(\mathbb{R}^n\). Moreover, \(Du(x)\in\Omega\)
for every \(x\in\mathbb{R}^n\), so we can obtain
\begin{equation} \label{g_j delta_j}
    \partial_e g_j(x) = (Du(x)-p_j)\cdot e \le (p_*-p_j)\cdot e =\delta_j, \quad \forall x\in\mathbb{R}^n.
\end{equation}
By \eqref{bounded}, for any $h\geq1$, we have \(|x|\le Ch\) on \(\overline S_h\) for some $C>0$. Since \(p_j\to p_*\) as $j\to\infty$, then \(K:=\sup_{j\geq1}|p_j|<\infty\). For \(x\in\overline{S}_h\), we therefore have
\begin{equation} \label{g_j}
    g_j(x)
  =u(x)-p_j\cdot x+p_j\cdot x_j-u(x_j)
  \le (1+CK)h+|p_j\cdot x_j-u(x_j)|.
\end{equation}
Define
\[
  h_j:=1 + |p_j\cdot x_j-u(x_j)|, \quad \ \ C_0:=2+CK.
\]
It follows from \eqref{g_j} that, for every \(j\geq1\) and \(h\ge h_j\),
\begin{equation} \label{g_j bound}
    g_j(x)\le C_0h, \quad \forall x\in \overline S_h.
\end{equation}
 
Fix \(j\geq1\) and \(h\ge h_j\). Let \(E_h\) be the interior of the John ellipsoid of \(S_h\), with center \(z_h\) and semiaxes
\(a_1\ge a_2\geq\cdots\ge a_n>0\). Let \(U_h\) be the span of the principal directions corresponding to semiaxes \(a_1,\ldots,a_d\) of $E_h$. Since \(e^\perp\) has codimension one, by dimension formula, we have
\[
  \dim(U_h\cap e^\perp)\ge d-1.
\]
Thus we can choose a \((d-1)\)-dimensional subspace \(V_h\subset U_h\cap e^\perp\) and form the central section
\[
  D_h:=E_h\cap(z_h+V_h).
\]
Write \(b_1\ge\cdots\ge b_{d-1}>0\) for the semiaxes of $D_h$.
On \(U_h\), the quadratic form defining the centered ellipsoid has
eigenvalues \(a_1^{-2}\le\cdots\le a_d^{-2}\). The restriction of $U_h$ to \(V_h\) defines \(D_h\) and has compressed eigenvalues
\(b_1^{-2}\le\cdots\le b_{d-1}^{-2}\). By Cauchy's interlacing theorem for compressed eigenvalues (see \cite{bhatia1997matrix}), we obtain
\[
  a_i^{-2}\le b_i^{-2}\le a_{i+1}^{-2}, \quad \forall 1\le i\le d-1.
\]
In particular, \(b_i\ge a_{i+1}\) for any $1\leq i\leq d-1$. Then by Lemma \ref{large}, we get \(\prod_{i=1}^d a_i \ge c_1 h^{d/2}\) for some $c_1>0$. Moreover, combining \eqref{bounded} and \eqref{inclusion}, we have \(a_1\le Ch\). Hence, we obtain
\begin{equation} \label{b_i geq a_i}
    \prod_{i=1}^{d-1} b_i \ge \prod_{i=1}^{d-1} a_{i+1} = \frac{\prod_{i=1}^{d} a_i}{a_1} \ge \frac{c_1}{C}\,h^{(d-2)/2}.
\end{equation}
Next, we extend the section $D_h$ in the direction \(e\). For any \(x\in D_h\subset\overline{S}_h\) and \(0\le t\le h/\delta_j\), by \eqref{g_j delta_j}, \eqref{g_j bound} and Newton-Leibniz formula, we have
\[
  g_j(x+te) =g_j(x)+\int_0^t\partial_e g_j(x+se)\,ds \le C_0h+t\delta_j \le (C_0+1)h.
\]
Thus, \(0\le g_j\le(C_0+1)h\) throughout the cylinder
\[
  \mathcal C_{j,h} := D_h+\left[0, h/\delta_j\right]e \subset \Pi_h:=z_h+V_h+\mathbb{R}e.
\]
Because \(e\perp V_h\), $\mathcal C_{j,h}$ is a right cylinder in the
\(d\)-dimensional affine plane \(\Pi_h\), and it contains an inscribed ellipsoid centered at \(z_h+  \frac{h}{2\delta_j} e\) with transverse semiaxes
\(b_1,\ldots,b_{d-1}\) and axial semiaxis \(h/(2\delta_j)\).

Let $D^2_{\Pi_h}u$ denotes the compression of the Hessian matrix of $u$ to $\Pi_h$, then by minimax principle for increasing eigenvalues (see \cite{bhatia1997matrix}), we have
\begin{equation*}
    \lambda_i(D^2_{\Pi_h}u) \geq \lambda_i(D^2u) >0, \quad \forall 1\le i\le d.
\end{equation*}
Since $D^2_{\Pi_h}g_j=D^2_{\Pi_h}u$, by condition \eqref{mM}, we can obtain
\begin{equation*}
   \det D^2_{\Pi_h}g_j = \prod_{i=1}^{d}\lambda_i(D^2_{\Pi_h}u) \ge \prod_{i=1}^{d}\lambda_i(D^2u) \ge m.
\end{equation*}
Moreover, on the inscribed ellipsoid of $\mathcal C_{j,h}$, \(0\le g_j\le (C_0+1)h\). Thus we may apply Lemma \ref{small} to \(g_j|_{\Pi_h}\) on the inscribed ellipsoid, and by \eqref{b_i geq a_i}, we can obtain
\begin{equation} \label{h d/2}
    \frac{c_1}{2C\delta_j}\,h^{d/2} \le  \frac{h}{2\delta_j}\prod_{i=1}^{d-1} b_i \le \left(\frac{2}{m}\right)^{1/2} \bigl(2(C_0+1)h\bigr)^{d/2}.
\end{equation}
Both sides of \eqref{h d/2} contain the same factor \(h^{d/2}\). Cancelling it yields
\begin{equation} \label{delta_j}
     \delta_j\ge \frac{c_1}{2C\,\bigl(2(C_0+1)\bigr)^{d/2}} \left(\frac{m}{2}\right)^{1/2}>0.
\end{equation}
The lower bound in \eqref{delta_j} is independent of \(j\), and thus it contradicts the fact that \(\delta_j\to0\) as $j\to\infty$. Consequently, we ultimately conclude that \(\Omega=\mathbb{R}^n\), and complete the proof of Theorem \ref{Th1}.
\end{proof}

\vspace{2mm}

\section{Liouville theorem} \label{Section 4}
In this section, we give the proof of the Liouville theorem by applying Theorem \ref{Th1}, the regularity theory in \cite{fernandez2022regularity}, and the rigidity results in \cite{chang2010liouville, shankar-yuan2022, zhou2026rigidity} of Hessian equations.

\begin{proof}[Proof of Theorem \ref{Th2}]
Let \(d:=n-k\) and $u\in C^2(\mathbb{R}^n)$ is a strict convex entire solution of the Hessian quotient equations \eqref{Snk}. Clearly, we have $D^2u>0$ in $\mathbb{R}^n$. Next, we show that $u$ satisfies condition \eqref{mM}. To see this, by Remark \eqref{remark 2}, we have
\begin{equation} \label{double bounded}
    1= \frac{\sigma_n(D^2u)}{\sigma_k(D^2u)} \le \prod_{i=1}^d \lambda_i(D^2u)  \le \binom nd \frac{\sigma_n(D^2u)}{\sigma_k(D^2u)} = \binom nd \quad \text{in} \quad \mathbb{R}^n.
\end{equation}
Thus, we can apply Theorem \ref{Th1} to deduce that the gradient $Du:\mathbb{R}^n\to\mathbb{R}^n$ is surjective. Specifically, $Du$ is a global \(C^1\) diffeomorphism onto \(\mathbb{R}^n\). Thus, we can define a global Legendre transform of $u$ as follows:
\[
 w(y) := x\cdot y-u(x),\quad x=(Du)^{-1}(y),\quad  y\in \mathbb{R}^n.
\]
Differentiation gives 
\begin{equation*}
    Dw(y)=x,\quad D^2w(y)=\left( D^2u(x) \right)^{-1}>0.
\end{equation*}
Then $w\in C^2(\mathbb{R}^n)$ is strictly convex, and by Remark \ref{remark 2}, $w$ solves the following global $d$-Hessian equations
\begin{equation} \label{d-Hessian}
    \sigma_d(D^2w) = 1 \quad \text{in} \quad \mathbb{R}^n.
\end{equation}
Since $1\leq k<n$, we have $1\leq d<n$. Next, we divide our discussions into three cases: $d=1$, $d=2$ and $3\le d<n$.

If \(d=1\), then \eqref{d-Hessian} reduces to $\Delta w=1$. Since $w$ is convex satisfying $\Delta w=1$, we have $0\le D^2w \le I$, where $I$ the $n\times n$ identity matrix. Thus each entry of $D^2w$ is a bounded entire harmonic function. It follows from the classical Liouville theorem (see Nelson \cite{nelson1961}) that $D^2w$ is constant. 

If \(d=2\), then \eqref{d-Hessian} is the $\sigma_2$ equation, by the regularity theory of the fully nonlinear equation, e.g., see \cite{fernandez2022regularity}, we can show that $w\in C^\infty(\mathbb{R}^n)$, and thus by the Liouville theorem of Chang-Yuan \cite{chang2010liouville} for almost convex smooth entire solution to the $\sigma_2$ equation, or the Liouville theorem of Shankar and Yuan \cite{shankar-yuan2022} for semiconvex smooth entire solution to the $\sigma_2$ equation, $D^2w$ is constant.

Finally, for \(3\le d<n\), by the recent rigidity result of Zhou-Zhu \cite{zhou2026rigidity} for convex $C^2$ entire solution to the $k$-Hessian equations for $3\leq k<n$, $D^2w$ is also constant.

To summarize, for each $1\leq k<n$, $D^2w$ is constant, and thus $D^2u$ is also constant, so $u$ is a quadratic polynomial.
\end{proof}

\begin{remark}
    In fact, from \eqref{double bounded}, for the general Hessian quotient equation $\sigma_n/\sigma_k=f$ in $\mathbb{R}^n$ with $f$ has positive upper and lower bounds, the gradient of the strictly convex solution of the equation remains surjective by Theorem \ref{Th1}.
\end{remark}

\section*{Acknowledgment}
This work is supported by the National Natural Science Foundation of China (No. 12271093), the Jiangsu Provincial Scientific Research Center of Applied Mathematics (No. BK20233002).

\section*{AI statement}
During the preparation of this manuscript, the authors used ChatGPT to assist in exploring possible approaches and checking technical details. The authors take full responsibility for the content of this manuscript.

\bibliographystyle{plain}
\bibliography{ref}

\end{sloppypar}
\end{document}